\documentclass[aos]{imsart}

\RequirePackage{amsthm,amsmath,amsfonts,amssymb}
\RequirePackage[authoryear]{natbib}
\PassOptionsToPackage{hyphens}{url}
\RequirePackage[colorlinks,citecolor=blue,urlcolor=blue]{hyperref}
\RequirePackage{booktabs}

\startlocaldefs
\theoremstyle{plain}
\newtheorem{theorem}{Theorem}
\newtheorem{corollary}{Corollary}
\theoremstyle{definition}
\newtheorem{assumption}{Assumption}
\newtheorem*{assumptionB}{Assumption B}
\endlocaldefs

\begin{document}

\begin{frontmatter}
\title{Bias and Variance of Nearest-Neighbour Mass Imputation Estimators for Integrating Probability and Nonprobability Samples}
\runtitle{Nearest-neighbour mass imputation estimators}

\begin{aug}
\author[A]{\fnms{Zefan}~\snm{Liu}\ead[label=e1]{z963liu@uwaterloo.ca}}
\author[A]{\fnms{Pengfei}~\snm{Li}\ead[label=e2]{pengfei.li@uwaterloo.ca}}
\author[A]{\fnms{Changbao}~\snm{Wu}\ead[label=e3]{cbwu@uwaterloo.ca}}
\address[A]{Department of Statistics and Actuarial Science, University of Waterloo \\ \printead[presep={ \ }]{e1,e2,e3}}
\end{aug}

\begin{abstract}
We study the asymptotic bias and variance of single-donor nearest-neighbour mass imputation estimators of a finite population mean in a two-sample data integration setting. A nonprobability sample contains observations on both the study and auxiliary variables, while a reference probability sample provides information on the auxiliary variables. We characterize the order of the matching bias, and identify conditions on the number of matching variables and the sampling fraction of the reference probability sample under which this bias is asymptotically negligible. We propose a bias-corrected estimator based on a working regression model. The correction removes the leading bias when the working model is correctly specified, 
and under model misspecification the corrected estimator retains the same asymptotic order for the matching bias as the unadjusted estimator. We derive asymptotic variances of the unadjusted and the bias-corrected estimators and construct a valid variance estimator. A simulation study illustrates the effectiveness of the bias correction and the performance of the variance estimator.
\end{abstract}



\end{frontmatter}

\section{Introduction}
\label{sec:intro}

Probability sampling and design-based inference have been the standard approach to finite population inference since \citet{Neyman_1934}. The inclusion probabilities are known under the sampling design, and valid inference on finite population parameters is achieved through survey weights without model assumptions on the study variable \citep{Wu_Thompson_2020}. In recent years, however, declining response rates and increasing costs of data collection have led to a growing interest in other data sources.

Nonprobability samples, such as those from web panels, are cheaper and quicker to obtain \citep{Baker_et_al_2013}. The main issue is that the mechanism by which units participate in such samples is unknown. Undercoverage and self-selection lead to systematic differences between a nonprobability sample and the target population \citep{Bethlehem_2010,Chen_Li_Wu_2023_Undercoverage}, and the resulting bias cannot be removed by increasing the sample size \citep{Meng_2018}. Valid inference requires auxiliary information on the target population \citep{Wu_2022}. Such information is often available from an existing probability sample.

This leads to the two-sample setting considered in this paper, where the study variable is observed only in the nonprobability sample and the auxiliary variables are observed in both the nonprobability sample and a reference probability sample from the same target population \citep{Rivers_2007,Chen_Li_Wu_2020,Wu_2022}. Three assumptions are commonly used under this setting: participation in the nonprobability sample is ignorable given the auxiliary variables; every unit in the target population has a positive participation probability; and participation is independent among different units.

Three approaches to inference have been developed under the two-sample setting; see \citet{Elliott_Valliant_2017}, \citet{Yang_Kim_2020}, and \citet{Wu_2022} for reviews. Inverse probability weighting uses the reciprocals of estimated participation probabilities as weights for units in the nonprobability sample \citep{Chen_Li_Wu_2020}. Model-based prediction uses an outcome regression model fitted with the nonprobability sample to predict the study variable for units in the reference probability sample \citep{Kim_Park_Chen_Wu_2021}. Doubly robust estimators combine the two approaches and are consistent if either the model for the participation probabilities or the outcome regression model is correctly specified \citep{Chen_Li_Wu_2020,Yang_Kim_Song_2020}. Properties of these estimators are established under the joint randomization of the assumed models and the probability sampling design, and the variance of an estimator typically has a component from each source of randomness \citep{Wu_2022}.

Mass imputation follows the model-based prediction approach. The study variable is not observed for any unit in the reference probability sample and is imputed using information from the nonprobability sample; the mass imputation estimator is then computed from the imputed values and the survey weights. \citet{Kim_Rao_2012} used mass imputation to combine two independent probability samples. For nonprobability samples, \citet{Kim_Park_Chen_Wu_2021} studied mass imputation based on a parametric model for the conditional mean function and developed variance estimators, and \citet{Chen_Yang_Kim_2022} considered nonparametric regression methods.

Nearest-neighbour mass imputation, first proposed by \citet{Rivers_2007} and known as sample matching, does not require a specified form for the outcome regression model. Each unit in the reference probability sample, called a recipient, is matched to a donor, which is the unit in the nonprobability sample with the closest values of the auxiliary variables, and the observed value of the study variable from the donor is used as the imputed value. \citet{Yang_Kim_Hwang_2021} established consistency and asymptotic normality of the nearest-neighbour mass imputation estimator, together with a consistent variance estimator, assuming that the sampling fraction of the reference probability sample is negligible. 
They noted that the bias due to imperfect matches, known as matching bias, can be negligible when the number of continuous matching variables is small and the nonprobability sample is very large. However, their analysis leaves open how the number of matching variables and the sampling fraction of the reference probability sample jointly affect the estimator's bias and variance, and in particular when the matching bias is negligible relative to the estimator's standard deviation. This matters for Wald-type inference because confidence intervals can fall short of their nominal coverage when the matching bias is appreciable on that scale, even when the variance is consistently estimated.
In this paper, we address this theoretical gap.

Nearest-neighbour methods have a long history in missing data analysis and causal inference. For survey data with nonresponse, \citet{Chen_Shao_2000} established consistency of estimators based on nearest-neighbour imputation and derived their asymptotic variances. Variance estimation was studied by \citet{Chen_Shao_2001}, \citet{Shao_2009} and \citet{Kim_Fuller_Bell_2011}, and \citet{Xia_Zhang_Fuller_2025} considered bias-adjusted estimators to address the matching bias,
which increases with the number of matching variables. In causal inference, \citet{Abadie_Imbens_2006} showed that matching estimators of average treatment effects can fail to be root-\(n\) consistent because of a conditional bias term whose order depends on the number of continuous matching variables, and \citet{Abadie_Imbens_2011} proposed a regression-based correction for this bias.
\citet{Viel_Truquet_Yamane_2025} obtained bounds on the conditional bias of matching estimators under covariate shift. 
These studies provide a basis for understanding matching bias in missing data and causal inference. Our two-sample setting differs in how donors and recipients enter the analysis. The participation mechanism determines which units are available as donors in the nonprobability sample, while the probability sampling design determines which units receive imputed values and how those units are weighted.

In this paper, we study the bias and variance of the nearest-neighbour mass imputation estimator of the finite population mean under the joint randomization framework involving the superpopulation model, the participation mechanism, and the probability sampling design.
We show how the number of continuous matching variables and the sampling fraction of the reference probability sample determine when the matching bias is asymptotically negligible relative to the estimator's standard deviation. Our contributions are summarized as follows.
\begin{itemize}
\item[(i)] 
We decompose the estimation error of the nearest-neighbour mass imputation estimator into three terms. We derive the asymptotic orders of the bias and variance. These results imply that the matching bias is asymptotically negligible relative to the estimator's standard deviation for up to four matching variables when the sampling fraction of the reference probability sample is negligible and for up to three when it is nonnegligible.
\item[(ii)] When the number of matching variables exceeds these thresholds, we propose a bias-corrected estimator based on a working regression model. When the working model is correctly specified, the correction can make the matching bias negligible for any fixed number of matching variables.  Even when the model is misspecified, the corrected estimator retains the same asymptotic upper bound on the matching bias as the unadjusted estimator, and their variances are asymptotically equivalent.

\item[(iii)] For both the unadjusted and bias-corrected estimators, we show that the asymptotic variance has a design component and a residual component. Both components contribute at leading order when the sampling fraction of the reference probability sample is nonnegligible. When this fraction is negligible, the residual component is asymptotically negligible relative to the design component. We construct a variance estimator that accounts for both components.

\item[(iv)] Our simulations show that matching bias can lead to substantial undercoverage of Wald-type confidence intervals as the number of matching variables increases. Bias correction brings coverage close to its nominal level when the working model is correctly specified, and including the residual variance component avoids substantial underestimation of the variance.
\end{itemize}

The rest of the paper is organized as follows. Section~\ref{sec:nni_decomposition} describes the setting, the estimator, and the decomposition of its error into three components. Section~\ref{sec:nni_asymptotic_theory} presents asymptotic results on the bias and variance of the estimator. The bias-corrected estimator is discussed in Section~\ref{sec:bias_correction}. Variance estimation is addressed in Section~\ref{sec:variance_estimation}. Results from simulation studies are reported in Section~\ref{sec:simulation_studies}. Some concluding remarks are given in Section~\ref{sec:conclusion}. Proofs of the theoretical results and additional simulation results are given in the Supplementary Material.

\section{Statistical Framework and Error Decomposition}
\label{sec:nni_decomposition}

Let $\mathcal U=\{1,2,\ldots,N\}$ be the set of labels for a finite population of size~$N$. Associated with unit~$i\in\mathcal U$ are values $(\mathbf x_i, y_i)$ of a vector of continuous auxiliary variables $\mathbf x\in\mathbb R^c$ and an outcome variable $y$, where $c$ denotes the dimension of $\mathbf x$. The finite population values~$\{(\mathbf x_i,y_i):i\in\mathcal U\}$ are assumed to be independent and identically distributed draws from a superpopulation model~$\xi$ on $(\mathbf x, y)$. The parameter of interest is the finite population mean
$\mu_y = N^{-1}\sum_{i=1}^N y_i$.

We consider a two-sample setting where a nonprobability sample contains measurements on both $\mathbf x$ and $y$ and a reference probability sample provides information on the auxiliary variables. Let~$\mathcal S_A\subset\mathcal U$ denote the set of units in the nonprobability sample with unknown participation mechanism $q$; let $\mathcal S_B\subset\mathcal U$ be the set of units in the reference probability sample with sampling design $p$. The data structure for the two samples is given by 
\begin{equation}
\{(\mathbf x_i,y_i): \ i\in\mathcal S_A\} \;\;\; {\rm and} \;\;\; \{(\mathbf x_i,d_i^B): \ i\in\mathcal S_B\},
\label{twosample.data}
\end{equation}%
where $d_i^B=(\pi_i^B)^{-1}$ is the survey weight for unit $i$ and $\pi_i^B=\mathbb P_p(i\in \mathcal S_B)$ is the first-order inclusion probability under the survey design $p$. Let $n_A=|\mathcal S_A|$ and~$n_B=|\mathcal S_B|$ be the sizes of the two samples. The two samples $\mathcal S_A$ and $\mathcal S_B$ are assumed to be independent given the finite population $\mathcal U$. We write~$\xi q$ for the joint randomization induced by the superpopulation model $\xi$ and the nonprobability sample participation mechanism $q$ for $\mathcal S_A$, and~$\xi qp$ for the joint randomization that also includes probability sample selection for $\mathcal S_B$. Unless stated otherwise, we evaluate bias and variance of the mass imputation estimator in Section~\ref{sec:nni_asymptotic_theory} under~$\xi qp$.

\subsection{Nearest-Neighbour Mass Imputation}
\label{subsec:nni_estimator}

Mass imputation was first introduced by \citet{Rivers_2007} as the so-called sample matching method under the two-sample setting in \eqref{twosample.data}. By treating the unobserved $y_i$'s in the reference probability sample $\mathcal S_B$ as missing values, the mass imputation estimator of $\mu_y$ is constructed as the HT-type estimator \citep{Horvitz_Thompson_1952} 
\begin{equation}
    \hat\mu_{\mathrm{NNI}}
    =
    \frac{1}{N}
    \sum_{i\in\mathcal S_B}
    d_i^B y_i^*,
    \label{eq:nni_estimator}
\end{equation}
where $y_i^*$ is an imputed value for $y_i$, $i\in \mathcal S_B$. The process involves building an imputation model using $\{(\mathbf x_i,y_i):i\in \mathcal S_A\}$ and imputing $y_i$ using the observed $\mathbf x_i$ for $i\in \mathcal S_B$. This paper considers the nearest-neighbour imputation method, as indicated by the subscript $\mathrm{NNI}$ in (\ref{eq:nni_estimator}). 

Computation of $ \hat\mu_{\mathrm{NNI}}$ only requires imputed values $y_i^*$ for $i\in \mathcal S_B$. Our proposed asymptotic analysis of bias and variance of the estimator involves a conceptually defined population quantity $ \mu_{y^*}= N^{-1}\sum_{i=1}^N y_i^*$. Let~$\|\mathbf x\|=(\mathbf x^\top\mathbf x)^{1/2}$. Define the donor index for unit~$i$ by
\[
    i_1
    =
    \begin{cases}
    i,
    & i\in\mathcal S_A,\\[3pt]
    \operatorname*{arg\,min}_{l\in\mathcal S_A}
    \|\mathbf x_l-\mathbf x_i\|,
    & i\notin\mathcal S_A.
    \end{cases}
\]
Ties among distinct donors may be resolved by a fixed deterministic rule. It follows that $y_i^*=y_{i_1}$ is uniquely defined for each $i$, $i=1,2,\ldots,N$, with the given donor sample $\mathcal S_A$, and 
\[
    \mathbb E_p
    \left(
        \hat\mu_{\mathrm{NNI}}
        \mid
        \{(\mathbf x_i,y_i):i\in\mathcal U\},\mathcal S_A
    \right)
    =
    \mu_{y^*},
\]
where $\mathbb E_p(\cdot)$ denotes expectation under the probability sampling design $p$ for the reference sample $\mathcal S_B$. The introduction of $ \mu_{y^*}$ and the identity given above play a crucial role in the decomposition of sources of error for the nearest-neighbour imputation estimator $\hat\mu_{\mathrm{NNI}}$.

\subsection{Exact Error Decomposition}
\label{subsec:error_decomposition}

The sources of error from the probability sampling design $p$ and mass imputation can be separated as 
$\hat\mu_{\mathrm{NNI}}-\mu_y = (\hat\mu_{\mathrm{NNI}}-\mu_{y^*}) + (\mu_{y^*}-\mu_y)$. This decomposition, however, is not directly useful since the two sources behind the second term, the participation mechanism $q$ for the nonprobability sample $\mathcal S_A$ and the nearest-neighbour imputation which implicitly uses the superpopulation model $\xi$, are still entangled. Let 
\[
    \psi(\mathbf x)=\mathbb E_\xi(y_i\mid\mathbf x_i=\mathbf x) \;\;\;\; {\rm and} \;\;\;\; \epsilon_i=y_i-\psi(\mathbf x_i),
\]
where $\mathbb E_\xi(\cdot)$ denotes expectation under the superpopulation model $\xi$. The residuals satisfy~$\mathbb E_\xi(\epsilon_i\mid\mathbf x_i)=0$. For a recipient~$i\notin\mathcal S_A$, imputing $y_i$ by $y_i^*=y_{i_1}$ leads to a change in the conditional mean by 
$\mathbb E_\xi(y_i^* - y_i\mid \mathbf x_{i_1},\mathbf x_i) = \psi(\mathbf x_{i_1})-\psi(\mathbf x_i)$. Moreover, dealing with the error term $\mu_{y^*}-\mu_y$ also requires handling multiple recipients which are assigned to the same donor in defining $\mu_{y^*}$.

Let~$R_i=\mathbf1\{i\in\mathcal S_A\}$ denote the participation indicator variable for the nonprobability sample $\mathcal S_A$. For each donor~$i \in \mathcal S_A$, define
$\omega_i =\sum_{j\in\mathcal U\setminus\mathcal S_A}\mathbf1\{j_1=i\}$ as the number of recipients matched to donor~$i$, and set $\omega_i=0$ for~$i\notin\mathcal S_A$. Substituting~$y_i=\psi(\mathbf x_i)+\epsilon_i$ into~$\mu_{y^*}-\mu_y$ and grouping residual terms by donor yields the exact decomposition
\begin{equation}
    \hat\mu_{\mathrm{NNI}}-\mu_y
    =
    D_{\mathrm{NNI}}
    +
    B_{\mathrm{NNI}}
    +
    E_{\mathrm{NNI}},
    \label{eq:nni_error_decomposition}
\end{equation}
where
\begin{equation}
\begin{aligned}
    D_{\mathrm{NNI}}
    &=
    \frac{1}{N}
    \sum_{i\in\mathcal S_B}
    d_i^B y_i^*
    -
    \frac{1}{N}
    \sum_{i=1}^N y_i^*,
    \\
    B_{\mathrm{NNI}}
    &=
    \frac{1}{N}
    \sum_{i=1}^N
    (1-R_i)
    \{\psi(\mathbf x_{i_1})-\psi(\mathbf x_i)\},
    \\
    E_{\mathrm{NNI}}
    &=
    \frac{1}{N}
    \sum_{i=1}^N
    \{R_i\omega_i-(1-R_i)\}
    \epsilon_i.
\end{aligned}
\label{eq:nni_components}
\end{equation}

The component $D_{\mathrm{NNI}}$ captures the sampling error arising from the selection of the reference probability sample $\mathcal S_B$; $B_{\mathrm{NNI}}$ captures discrepancies in conditional means between recipients and their nearest-neighbour donors; and $E_{\mathrm{NNI}}$ captures the contribution of the superpopulation residuals, accounting for donor reuse. 

The distinction between sampling and imputation errors has a long history in survey inference \citep{Sarndal_1992}. For matching estimators of treatment effects, \citet{Abadie_Imbens_2006} separate conditional mean discrepancies from weighted residuals. The decomposition here also includes the probability sampling error in estimating the conceptual population mean $\mu_{y^*}$. Section~\ref{sec:nni_asymptotic_theory} presents the bias and variance of the nearest-neighbour mass imputation estimator under the joint randomization of $\xi qp$.

\section{Asymptotic Results on Bias and Variance of $\hat\mu_{\mathrm{NNI}}$}
\label{sec:nni_asymptotic_theory}

For asymptotic development, we assume that there is a sequence of finite populations $\mathcal U_{\nu}$, $\nu = 1,2,\ldots$, such that the population size $N_{\nu}$ and the sample sizes $n_{A\nu}$ and $n_{B\nu}$ all tend to infinity as $\nu \to \infty$. The index $\nu$ will be suppressed for notational simplicity. All limiting processes are understood as $\nu \to \infty$ but are conveniently denoted as $N\to \infty$. The dimension $c$ of the covariates $\mathbf x$ remains fixed. For two positive deterministic sequences $a_N$ and $b_N$, $a_N\asymp b_N$ means that $a_N=O(b_N)$ and~$b_N=O(a_N)$ hold simultaneously.

\subsection{Assumptions}
\label{subsec:asymptotic_framework}

We first state conditions on the covariates $\mathbf x$ and the conditional distribution of $y$ given $\mathbf x$. Let~$F_{\mathbf x}$ be the marginal distribution of~$\mathbf x$ under~$\xi$ with support $\mathcal X \subset\mathbb R^c$. Let $\sigma^2(\mathbf x)=\operatorname{Var}_\xi(y_i\mid\mathbf x_i=\mathbf x)$ be the conditional variance function. Note that $\psi(\mathbf x) = \mathbb E_\xi(y_i\mid\mathbf x_i=\mathbf x)$ is the conditional mean function. 

\begin{assumption}
    $\mathcal X$ is a compact and convex subset of~$\mathbb R^c$ with nonempty interior.
    \label{A1}
\end{assumption}

\begin{assumption}
    $F_{\mathbf x}$ is absolutely continuous with respect to Lebesgue measure and has a density~$f_{\mathbf x}$ satisfying
    $0<\underline C_{f_{\mathbf x}}
        \leq
        f_{\mathbf x}(\mathbf x)
        \leq
        \overline C_{f_{\mathbf x}}<\infty, \; 
        \mathbf x\in\mathcal X$ 
    for some constants~$\underline C_{f_{\mathbf x}}$ and~$\overline C_{f_{\mathbf x}}$.
    \label{A2}
\end{assumption}

\begin{assumption}
    The conditional mean function $\psi$ is Lipschitz continuous on~$\mathcal X$ and has bounded partial derivatives up to order two in the interior of~$\mathcal X$.
    \label{A3}
\end{assumption}

\begin{assumption}
    The conditional variance function $\sigma^2$ is Lipschitz continuous on~$\mathcal X$ and satisfies $\sigma^2(\mathbf x)\geq\underline C_{\sigma^2}>0$ for $\mathbf x\in\mathcal X$.
    \label{A4}
\end{assumption}

\begin{assumption}
    The conditional fourth moment of $y$ given $\mathbf x$ is uniformly bounded, i.e., 
    $\sup_{\mathbf x\in\mathcal X}
        \mathbb E_\xi(y_i^4\mid\mathbf x_i=\mathbf x)
        <
        \infty$. 
    \label{A5}
\end{assumption}

Assumptions on compact convex support and a density bounded above and away from zero are also used by~\citet{Abadie_Imbens_2006} and
\citet{Yang_Kim_Hwang_2021} in their respective analyses of matching estimators and nearest-neighbour mass imputation.
The Lipschitz conditions on the conditional mean and variance functions, positive conditional variance, and bounded conditional fourth moments have counterparts in Assumption~4 of~\citet{Abadie_Imbens_2006}; Assumption~\ref{A3} additionally bounds the interior curvature of the mean function. 

We next specify the participation mechanism $q$ for the nonprobability sample $\mathcal S_A$. Let   
$\mathbf X_N=(\mathbf x_1,\ldots,\mathbf x_N)$, $\mathbf Y_N=(y_1,\ldots,y_N)$, and $\mathbf R_N=(R_1,\ldots,R_N)$, where $R_i=\mathbf1\{i\in\mathcal S_A\}$. 

\begin{assumption}
    Conditional on the finite population covariates, participation in the nonprobability sample is independent of the outcome variable, i.e., 
    $\mathbf R_N
        \mathbin{\perp\!\!\!\perp}
        \mathbf Y_N
        \mid
        \mathbf X_N$. 
    \label{A6}
\end{assumption}

\begin{assumption}
    There exists~$\eta\in(0,1/2)$ such that $\eta\leq e(\mathbf x)\leq1-\eta$ for every~$\mathbf x\in\mathcal X$, where $e(\mathbf x)=\mathbb P_{q}(R_i=1\mid\mathbf x_i=\mathbf x)$ is the function for participation probabilities. 
    \label{A7}
\end{assumption}

\begin{assumption}
    The joint conditional probability of~$\mathbf R_N$ given~$\mathbf X_N$ is specified by 
    $\mathbb P_{q}
        (\mathbf R_N=\mathbf r_N\mid\mathbf X_N)
        =
        \prod_{i=1}^N
        e(\mathbf x_i)^{r_i}
        \{1-e(\mathbf x_i)\}^{1-r_i}$, where 
        $\mathbf r_N\in\{0,1\}^N$.
    \label{A8}
\end{assumption}

Assumption~\ref{A6} states that participation in the nonprobability sample is ignorable. Assumption~\ref{A7} is a stronger version of the so-called positivity assumption. It implies that the sampling fraction of the nonprobability sample is nonnegligible.  Assumption~\ref{A8} states that participation in the nonprobability sample is independent among different units. These assumptions are central to inference from nonprobability samples~\citep{Chen_Li_Wu_2020,Kim_Park_Chen_Wu_2021}. 

We also impose the following condition on the covariate distribution of the donors. Let $F_1=F_{\mathbf x|R=1}$ be this distribution and~$f_1$ be its density.

\begin{assumption}
    \label{A10}
    The density~$f_1$ has bounded first-order derivatives in the interior of~$\mathcal X$.
\end{assumption}

Assumption~\ref{A10} limits the local rate of change of the donor density, a restriction related to the Lipschitz density condition of~\citet{Viel_Truquet_Yamane_2025}.

The final condition concerns the sampling design for the reference probability sample $\mathcal S_B$, which is assumed to have a fixed sample size $n_B$. Let~$\pi_i^B$ and~$\pi_{ij}^B$ be the first- and second-order inclusion probabilities, which may depend on $\mathbf X_N$.

\begin{assumption}
    Conditional on the realized finite population covariates, there exist constants~$0<e_1\leq e_2<\infty$ and~$C_p<\infty$, independent of~$N$ and the realized covariates, such that
$e_1 \leq N\pi_i^B / n_B \leq e_2$, $i\in\mathcal U$, and 
$ |\pi_{ij}^B-\pi_i^B\pi_j^B|\leq C_p n_B / N^2$, $ i,j\in\mathcal U,\ i\ne j$. 
    \label{A12}
\end{assumption}

The first part of Assumption~\ref{A12} has the same form as Assumption~4(i) of~\citet{Yang_Kim_Hwang_2021}. Our asymptotic results allow $n_B\asymp N$ as well as $n_B=o(N)$. The results presented in \citet{Yang_Kim_Hwang_2021} require the sampling fraction $n_B/N$ to be negligible, i.e., $n_B=o(N)$.

\subsection{Components of Bias}
\label{subsec:bias}

The bias of the nearest-neighbour mass imputation estimator $\hat\mu_{\mathrm{NNI}}$ is determined by the expectations of the three components given in (\ref{eq:nni_components}). The following results isolate the contribution from each term.

\begin{theorem}
\label{theorem_bias}
Suppose Assumptions~\ref{A1}--\ref{A3} and~\ref{A6}--\ref{A10} hold. Then
 (i)   $\mathbb E_{\xi qp}(D_{\mathrm{NNI}})=0$;
 (ii)   $\mathbb E_{\xi qp}(E_{\mathrm{NNI}})=0$;
 (iii)   $\mathbb E_{\xi qp}(B_{\mathrm{NNI}})=O(N^{-2/c})$.
\end{theorem}

Results~(i) and~(ii) can be proved through a suitable sequence of conditioning arguments. For instance, conditional on the finite population values ($\xi$) and the nonprobability sample membership ($q$), we have $\mathbb E_p(D_{\mathrm{NNI}})=0$, which leads to 
$\mathbb E_{\xi qp}(D_{\mathrm{NNI}}) = \mathbb E_{\xi q}\{\mathbb E_p(D_{\mathrm{NNI}})\} =0$. Consequently, the bias of the estimator 
$\hat\mu_{\mathrm{NNI}}$ is given by 
$\mathbb E_{\xi qp}(\hat\mu_{\mathrm{NNI}}-\mu_y) = \mathbb E_{\xi qp}(B_{\mathrm{NNI}})$, which is sometimes called the matching bias. 

The order of the bias, $O(N^{-2/c})$, depends on the dimension $c$ of the covariates $\mathbf x$ used in the matching. Part~(iii) is proved by examining a ball centred at a recipient's covariates with radius equal to its distance from the nearest donor. Two scenarios need to be addressed separately: when the ball lies inside the support $\mathcal X$, a directional cancellation argument can be applied; when the ball reaches the boundary, the contribution to the bias is bounded separately. The argument uses derivatives only in the interior of $\mathcal X$. A similar directional cancellation argument is used by \citet[Section~II.A]{Viel_Truquet_Yamane_2025} for matching estimators under covariate shift, leading to a bound of the same order for the conditional matching bias on common supports when $c\geq2$. Their results require the conditional mean function to be twice continuously differentiable on an open neighbourhood of the support. The order $N^{-2/c}$ cannot be improved in general, as shown by \citet[Theorem~1]{Abadie_Imbens_2006} for matching estimators of average treatment effects.

\subsection{Components of Variance}
\label{subsec:variance}

The following theorem presents results on variances and covariances among the three components defined in (\ref{eq:nni_components}).

\begin{theorem}
\label{theorem_var}
Suppose Assumptions~\ref{A1}--\ref{A4}, \ref{A6}--\ref{A8} and~\ref{A12} hold.  
\begin{enumerate}
    \item[(i)]
    The variance component attributed to the probability sampling design $p$ satisfies
    \[
        \operatorname{Var}_{\xi qp}(D_{\mathrm{NNI}})
        =
        \mathbb E_\xi
        \left[
            \operatorname{Var}_p
            \left(
                \frac{1}{N}
                \sum_{i\in\mathcal S_B}
                d_i^B y_i
            \right)
        \right]
        +
        o(n_B^{-1})
        =
        O(n_B^{-1}),
    \]
where $\operatorname{Var}_p(\cdot)$ denotes the design-based variance under $p$. 
    \item[(ii)]
    The variance component attributed to the residual components under $\xi$ satisfies
    \[
    \operatorname{Var}_{\xi qp}(E_{\mathrm{NNI}})
    =\frac{1}{N^2}\mathbb E_{\xi q}
      \left\{\sum_{j\in\mathcal S_A}\omega_j^2\sigma^2(\mathbf x_j)
       +\sum_{i\notin\mathcal S_A}\sigma^2(\mathbf x_i)\right\}
    \asymp N^{-1}.
    \]

    \item[(iii)] The variance component attributed to matching in nearest-neighbour imputation satisfies 
    $\operatorname{Var}_{\xi qp}(B_{\mathrm{NNI}})=O(N^{-1-2/c})$.

    \item[(iv)]
    The three components~$D_{\mathrm{NNI}}$,~$B_{\mathrm{NNI}}$ and~$E_{\mathrm{NNI}}$ are pairwise uncorrelated under~$\xi qp$.
\end{enumerate}
\end{theorem}

Part~(i) of Theorem~\ref{theorem_var} shows that the design variance component is the same, up to a term of the order $o(n_B^{-1})$, as the expected design-based variance of the Horvitz--Thompson estimator based on the actual $y_i$; both are of the order $O(n_B^{-1})$ under Assumption~\ref{A12}. 
Part~(ii) shows how replacing the unobserved residuals by reusing donor residuals contributes to the variance of~$E_{\mathrm{NNI}}$. For matching estimators of average treatment effects, the limit of the corresponding variance term is derived by \citet{Abadie_Imbens_2006} for a scalar matching variable and by \citet{Chen_Han_2024} for the general case, under continuity conditions on the covariate densities. 
Part~(iii) concerns variation in the differences of conditional means between donors and recipients. The proof involves separating variations in recipient covariates, donor covariates, and the number of donors. 
The resulting order of the variance component is $O(N^{-1-2/c})$, which is asymptotically negligible relative to the residual variance component in Part~(ii). Theorem~4 of \citet{Viel_Truquet_Yamane_2025} gives, under their conditions, a bound of the order $N^{-\min(3,\,4/c)}$ on~$\mathbb E_{\xi q}(B_{\mathrm{NNI}}^2)$, which leads to the order in Part~(iii) when $c\leq2$ but not when $c>2$. 
The covariance between any pair of the three error components can be shown to be exactly zero by the same conditioning arguments used in the proof of Theorem~\ref{theorem_bias}. 

\begin{corollary}
\label{cor:variance_scale}
Under the assumptions of Theorem~\ref{theorem_var}, we have $\operatorname{Var}_{\xi qp}(\hat\mu_{\mathrm{NNI}}-\mu_y)\asymp n_B^{-1}$. 
If $n_B/N = o(1)$, we have
\begin{equation}
\operatorname{Var}_{\xi qp}(\hat\mu_{\mathrm{NNI}}-\mu_y) = \operatorname{Var}_{\xi qp}(D_{\mathrm{NNI}}) + o(n_B^{-1}).
    \label{eq:total_variance_one}
\end{equation}
If $n_B\asymp N$, we have 
\begin{equation}
\operatorname{Var}_{\xi qp}(\hat\mu_{\mathrm{NNI}}-\mu_y) 
= \operatorname{Var}_{\xi qp}(D_{\mathrm{NNI}}) + \operatorname{Var}_{\xi qp}(E_{\mathrm{NNI}}) + o(n_B^{-1}).
    \label{eq:total_variance_two}
\end{equation}
\end{corollary}

The results of Corollary~\ref{cor:variance_scale} provide a route to variance estimation for the estimator $\hat\mu_{\mathrm{NNI}}$. In particular, when the sampling fraction $n_B/N$ of the reference probability sample $\mathcal S_B$ is negligible, variance estimation amounts to estimating the design-based variance component 
related to $\operatorname{Var}_{\xi qp}(D_{\mathrm{NNI}})$, which is the scenario discussed in \citet{Yang_Kim_Hwang_2021}.

\subsection{The Effect of Matching Bias}
\label{subsec:matching_bias_negligibility}

We now examine the effect of the bias of~$\hat\mu_{\mathrm{NNI}}$ in relation to the standard deviation of the estimator. Results from Theorem~\ref{theorem_bias} and Corollary~\ref{cor:variance_scale} show that the matching bias is at most of the order $N^{-2/c}$ and the standard deviation is of the order $n_B^{-1/2}$. Consequently, a sufficient condition for the matching bias to be negligible is $n_B^{1/2}N^{-2/c} \to 0$. 

\begin{corollary}
\label{cor:matching_bias}
Under the assumptions of Theorems~\ref{theorem_bias} and~\ref{theorem_var}, a sufficient condition for the matching bias of the nearest-neighbour mass imputation estimator to be negligible is $n_B=o(N^{4/c})$. When $n_B\asymp N$, the condition reduces to $c<4$. When $n_B/N = o(1)$, the condition holds for $c\leq4$ but requires $n_B=o(N^{4/c})$ if $c>4$. 
\end{corollary}

The order of the matching bias remains unchanged as $O(N^{-2/c})$ regardless of the scenarios for $n_B$. Consequently, a negligible sampling fraction (i.e., $n_B/N = o(1)$) alone does not guarantee negligible matching bias for the nearest-neighbour mass imputation estimator $\hat\mu_{\mathrm{NNI}}$ with higher-dimensional covariates.

\section{Bias Correction}
\label{sec:bias_correction}

The primary source of bias of the nearest-neighbour mass imputation estimator is the imperfect matches of covariates between donors and recipients. Regression adjustment after matching has been used to reduce bias in the estimation of causal parameters \citep{Rubin_1973,Abadie_Imbens_2011}. \citet{Yang_Kim_2020_PMM} and \citet{Xia_Zhang_Fuller_2025} study the adjustment in nearest-neighbour imputation for missing survey data. \citet{Holzmann_Meister_2026} propose a different bias correction for matching estimators based on polynomial fits within higher-order Voronoi cells. In this section, we construct a bias-corrected nearest-neighbour mass imputation estimator under the practical assumption that information on the donor covariates $\mathbf x_{i_1}$ is retained along with the imputed $y_i^*$ for each recipient.

\subsection{Bias-Adjusted Imputation}
\label{subsec:bias_corrected_nni_estimator}

Let~$\hat\psi$ be a fitted mean function based on a working outcome regression model and the observed $(\mathbf x_i,y_i)$, $i\in \mathcal S_A$. The bias-corrected nearest-neighbour mass imputation estimator is defined as 
$ \hat\mu^{\mathrm{bc}}_{\mathrm{NNI}} = N^{-1}\sum_{i\in\mathcal S_B}d_i^B\tilde y_i^*$, where 
\begin{equation}
    \tilde y_i^* = y_i^* + \hat\psi(\mathbf x_i) - \hat\psi(\mathbf x_{i_1}), \;\;\;  i\in\mathcal U.
\label{eq:nni_bc_estimator}
\end{equation}
If unit $i$ is a donor, we have $i_1=i$ and~$\tilde y_i^*=y_i$. If unit $i$ is a recipient, we have $\tilde y_i^* = \hat\psi(\mathbf x_i) + \{y_{i_1}-\hat\psi(\mathbf x_{i_1})\}$. The bias-adjusted imputed value thus combines the fitted mean of the recipient and the fitted residual of its assigned donor.

Our use of the outcome regression differs from predictive mean matching, where fitted values are used for selecting donors \citep{Yang_Kim_2020_PMM,Czerniawska_Chlebicki_Chrostowski_Beresewicz_2026}. With a fitted model for predictive mean matching, the assignments of donors depend directly on the outcome variable. Our proposed bias-corrected estimator uses covariate values to determine donor assignments, and the fitted regression model is used for residual adjustment.

Using a similarly defined conceptual population mean $N^{-1}\sum_{i=1}^N \tilde{y}_i^*$ with the given $\mathcal S_A$, the bias-corrected estimator admits the following exact error decomposition: 
\begin{equation}
    \hat\mu^{\mathrm{bc}}_{\mathrm{NNI}}-\mu_y
    =
    D^{\mathrm{bc}}_{\mathrm{NNI}}
    +
    B^{\mathrm{bc}}_{\mathrm{NNI}}
    +
    E_{\mathrm{NNI}},
    \label{eq:nni_bc_error_decomposition}
\end{equation}
where
\begin{equation}
\begin{aligned}
    D^{\mathrm{bc}}_{\mathrm{NNI}}
    &=
    \frac{1}{N}
    \sum_{i\in\mathcal S_B}
    d_i^B\tilde y_i^*
    -
    \frac{1}{N}
    \sum_{i=1}^N
    \tilde y_i^*,
    \\
    B^{\mathrm{bc}}_{\mathrm{NNI}}
    &=
    \frac{1}{N}
    \sum_{i=1}^N
    (1-R_i)
    \left[
        \{\psi(\mathbf x_{i_1})-\hat\psi(\mathbf x_{i_1})\}
        -
        \{\psi(\mathbf x_i)-\hat\psi(\mathbf x_i)\}
    \right],
\end{aligned}
\label{eq:nni_bc_components}
\end{equation}
and $E_{\mathrm{NNI}}$ is defined in (\ref{eq:nni_components}). By the same conditioning arguments as for Theorem~\ref{theorem_var}(iv), $D^{\mathrm{bc}}_{\mathrm{NNI}}$ is still uncorrelated with the other two terms. However, since the fitted $\hat\psi$ uses $y_i$ for $i\in \mathcal S_A$, there is generally a nonzero correlation between $B^{\mathrm{bc}}_{\mathrm{NNI}}$ and $E_{\mathrm{NNI}}$, which needs to be considered for variance estimation.

\subsection{Ridge Regression}
\label{subsec:bias_correction_linear_working_models}

The bias-corrected estimator $\hat\mu^{\mathrm{bc}}_{\mathrm{NNI}}$ requires fitting an outcome regression model. Note that $\mathbb E_{\xi q}(y_i\mid\mathbf x_i,R_i=1)=\psi(\mathbf x_i)$ under Assumption~\ref{A6}. We propose to fit a working model by ridge regression~\citep{Hoerl_Kennard_1970} using observations $(\mathbf x_i, y_i)$ from $\mathcal S_A$ and a prespecified set of basis functions. Let~$\mathbf b(\mathbf x)=\bigl(b_1(\mathbf x),\ldots,b_K(\mathbf x)\bigr)^\top$ denote the basis vector, with the intercept treated separately. Let $\boldsymbol\mu_{b,1}=\mathbb E_{\xi q}\{\mathbf b(\mathbf x)\mid R=1\}$ and 
$\mathbf S_{bb} = \mathbb E_{\xi q} [
        \{\mathbf b(\mathbf x)-\boldsymbol\mu_{b,1}\}
        \{\mathbf b(\mathbf x)-\boldsymbol\mu_{b,1}\}^\top
        \mid R=1]$. 

\begin{assumptionB}
The map~$\mathbf b:\mathcal X\to\mathbb R^K$ is prespecified and deterministic with a fixed $K$. Each~$b_k$ is Lipschitz continuous on~$\mathcal X$ and has bounded first- and second-order partial derivatives in the interior of $\mathcal X$, and the matrix $\mathbf S_{bb}$ is positive definite.
\end{assumptionB}

Assumption~B requires the basis functions to be smooth with no collinearity among them under $R=1$. Correct specification of the basis functions for the working model is an additional condition for Theorem~\ref{theorem_bias_correction}(iii).

For a deterministic sequence~$\lambda_N>0$, define the ridge coefficients by
\begin{equation}
    (\hat\alpha_{\lambda_N},\hat{\boldsymbol\gamma}_{\lambda_N})
    =
    \operatorname*{arg\,min}_{(\alpha,\boldsymbol\gamma)\in\mathbb R\times\mathbb R^K}
    \left\{
        \frac{1}{n_A}
        \sum_{i\in\mathcal S_A}
        \bigl[y_i-\alpha-\boldsymbol\gamma^\top\mathbf b(\mathbf x_i)\bigr]^2
        +
        \lambda_N\|\boldsymbol\gamma\|^2
    \right\}.
    \label{eq:ridge_working_model}
\end{equation}
The intercept $\alpha$ is unpenalized and cancels from every recipient--donor adjustment. Let $\hat\psi(\mathbf x)=\hat\psi_{\lambda_N}(\mathbf x)=\hat\alpha_{\lambda_N}+\hat{\boldsymbol\gamma}_{\lambda_N}^\top\mathbf b(\mathbf x)$ be the fitted mean function.

\subsection{Bias and Variance of the Bias-Corrected Estimator}

The following theorem presents asymptotic results on bias and variance of the bias-corrected estimator under the joint randomization of $\xi qp$.
Part~(iii) of the theorem also relates the bias to the penalty parameter when the working model is correctly specified. 

\begin{theorem}
\label{theorem_bias_correction}
Suppose Assumptions~\ref{A1}--\ref{A3} and~\ref{A5}--\ref{A12} hold, and Assumption~B also holds for the working model fitted by ridge regression with the sequence of penalty parameters satisfying $\lambda_N^{-1}=O(N^{a_\lambda})$ for some fixed constant $a_\lambda>0$. 
\begin{enumerate}
    \item[(i)]
    The component $D^{\mathrm{bc}}_{\mathrm{NNI}}$ satisfies $\mathbb E_{\xi qp}(D^{\mathrm{bc}}_{\mathrm{NNI}})=0$ and
    $\operatorname{Var}_{\xi qp}
        (D^{\mathrm{bc}}_{\mathrm{NNI}})
        =
        \operatorname{Var}_{\xi qp}
        (D_{\mathrm{NNI}})
        +
        o(n_B^{-1})$.

    \item[(ii)]
    The component $B^{\mathrm{bc}}_{\mathrm{NNI}}$ satisfies
    $\mathbb E_{\xi qp}(B^{\mathrm{bc}}_{\mathrm{NNI}}) = O(N^{-2/c})$ and 
     $\operatorname{Var}_{\xi qp}(B^{\mathrm{bc}}_{\mathrm{NNI}}) = O(N^{-1-2/c})$.
    
    \item[(iii)]
    If there exist fixed coefficients~$\alpha_0\in\mathbb R$ and~$\boldsymbol\gamma_0\in\mathbb R^K$, independent of~$N$, such that
    $\psi(\mathbf x)
        =
        \alpha_0
        +
        \boldsymbol\gamma_0^\top\mathbf b(\mathbf x), \; \mathbf x\in\mathcal X$, 
    then
    $\mathbb E_{\xi qp}
        (B^{\mathrm{bc}}_{\mathrm{NNI}})
        =
        O(\lambda_N  N^{-2/c})$.
\end{enumerate}
\end{theorem}

Parts~(i) and~(ii) of Theorem~\ref{theorem_bias_correction} show that the asymptotic orders of bias and variance of the bias-corrected estimator, whether the working model is correctly specified or not, remain the same as those of the unadjusted estimator $\hat\mu_{\mathrm{NNI}}$. The covariance between $B^{\mathrm{bc}}_{\mathrm{NNI}}$ and $E_{\mathrm{NNI}}$ is of the order $O(N^{-1-1/c})$ by the Cauchy--Schwarz inequality, and thus is asymptotically negligible. Part~(iii) of the theorem indicates that, when the working model is correctly specified, the order of the bias of the bias-corrected estimator $\hat\mu^{\mathrm{bc}}_{\mathrm{NNI}}$ reduces to $O(\lambda_N  N^{-2/c})$. In this case, the bias of $\hat\mu^{\mathrm{bc}}_{\mathrm{NNI}}$ becomes negligible if $n_B=o(\lambda_N^{-2}N^{4/c})$. The condition holds for any $c$ if $\lambda_N  \asymp N^{-a_{\lambda}}$ with $a_\lambda\geq1/2$.

\section{Variance Estimation}
\label{sec:variance_estimation}

By Corollary~\ref{cor:variance_scale}, variance estimation for the nearest-neighbour mass imputation estimator $\hat\mu_{\mathrm{NNI}}$ always amounts to estimating the two variance components $\operatorname{Var}_{\xi qp}(D_{\mathrm{NNI}})$ and $\operatorname{Var}_{\xi qp}(E_{\mathrm{NNI}})$, although the latter is asymptotically negligible relative to the former when the sampling fraction $n_B/N$ of the reference probability sample $\mathcal S_B$ is negligible. The final variance estimator has the form $\hat{V}_{\mathrm{NNI}} = \hat{V}_D+\hat{V}_E$ to be described below. The variance estimator for the bias-corrected estimator $\hat\mu^{\mathrm{bc}}_{\mathrm{NNI}}$ has the same form.

\subsection{Estimation of the Design Variance Component}
\label{subsec:probability_sampling_variance}

Conditional on the finite population values and the nonprobability sample $\mathcal S_A$, the imputed values $\{y_i^*:i\in\mathcal U\}$ are fixed and $\mathbb E_p(D_{\mathrm{NNI}})=0$. It follows that
$\operatorname{Var}_{\xi qp}(D_{\mathrm{NNI}}) = \mathbb E_{\xi q}(V_D)$, where $V_D=\operatorname{Var}_p(N^{-1}\sum_{i\in\mathcal S_B}d_i^B y_i^*)$ is the variance of the Horvitz--Thompson estimator $\hat\mu_{\mathrm{NNI}}$ under the survey design $p$. Estimating $\operatorname{Var}_{\xi qp}(D_{\mathrm{NNI}})$ thus amounts to estimating the design-based variance $V_D$. 

Let $\pi_i^B=1/d_i^B$ and $\pi_{ij}^B$ be the first- and second-order inclusion probabilities under the survey design for $\mathcal S_B$. The design-based variance $V_D$ can be estimated by
\[
\hat{V}_D = \frac{1}{N^2}\sum_{i\in \mathcal S_B}\sum_{j\in \mathcal S_B}\frac{\pi_{ij}^B-\pi_i^B\pi_j^B}{\pi_{ij}^B}\frac{y_i^*}{\pi_i^B}\frac{y_j^*}{\pi_j^B},
\]
which only involves the imputed values $y_i^*$, $i\in \mathcal S_B$, available from the mass-imputed dataset. For the bias-corrected estimator $\hat\mu^{\mathrm{bc}}_{\mathrm{NNI}}$, the same argument applies to $D^{\mathrm{bc}}_{\mathrm{NNI}}$, since the fitted $\hat\psi$ is also fixed under the conditioning, and $y_i^*$ in $\hat{V}_D$ is replaced by $\tilde{y}_i^*$.

The second-order inclusion probabilities $\pi_{ij}^B$ are typically unavailable for the reference probability sample $\mathcal S_B$. Approximation formulas involving only the first-order inclusion probabilities are often used in practice. See, for instance, 
\citet{Hajek_1964} and \citet{Berger_2004}. 
\citet{Haziza_Mecatti_Rao_2008}
compared such methods under the Rao--Sampford unequal probability sampling design. Further details can be found in \cite{Wu_Thompson_2020}.

\subsection{Estimation of the Residual Variance Component}
\label{subsec:residual_component_variance}

The residual variance component from Part~(ii) of Theorem~\ref{theorem_var} is given by 
$\operatorname{Var}_{\xi qp}(E_{\mathrm{NNI}})
    = N^{-2}\mathbb E_{\xi q}\{\sum_{j\in\mathcal S_A}\omega_j^2\sigma^2(\mathbf x_j) + \sum_{i\notin\mathcal S_A}\sigma^2(\mathbf x_i)\}$,
 where $\omega_j$ is the frequency of donor $j$ being used and $\sigma^2(\mathbf x_i) = \operatorname{Var}_{\xi}(y_i \mid \mathbf x_i)$ is the variance function under the superpopulation model $\xi$. It follows that 
estimating $\operatorname{Var}_{\xi qp}(E_{\mathrm{NNI}})$ amounts to estimating 
\[
 V_E = \frac1{N^2}\left\{
 \sum_{j\in\mathcal S_A}\omega_j^2\sigma^2(\mathbf x_j)
 +\sum_{i\notin\mathcal S_A}\sigma^2(\mathbf x_i)\right\}.
\]
Note that the component $\operatorname{Var}_{\xi qp}(E_{\mathrm{NNI}})$, and consequently $V_E$, does not depend on the reference probability sample $\mathcal S_B$.

One of the major challenges in estimating $V_E$ is the fact that
$\omega_i =\sum_{j\in\mathcal U\setminus\mathcal S_A}\mathbf1\{j_1=i\}$ is defined for each $i\in \mathcal S_A$ over all recipients outside $\mathcal S_A$ for the entire finite population and hence is not directly computable with the given samples $\mathcal S_A$ and $\mathcal S_B$. 
Our proposed strategy towards a practical solution is to first replace $\mathbf x_i$ in the second term of $V_E$ by the value of its donor, $\mathbf x_{i_1}$, and consider 
\[
 V_E^* = \frac1{N^2}\left\{
 \sum_{j\in\mathcal S_A}\omega_j^2\sigma^2(\mathbf x_j)
 +\sum_{i\notin\mathcal S_A}\sigma^2(\mathbf x_{i_1})\right\}.
\]
Under the Lipschitz condition in Assumption~\ref{A4}, the nearest-neighbour distance bound in Lemma~S.2 of the Supplementary Material leads to 
$\mathbb E_{\xi q}|V_E^*-V_E| = O(N^{-1-1/c})=o(N^{-1})$. Our task is then shifted to estimating $V_E^*$. 
 
 A crucial observation from $V_E^*$ is that each donor $j$ contributes its residual variance (i.e., $\sigma^2(\mathbf x_j)$) 
$\omega_j^2$ times through the first sum and~$\omega_j$ times through the second sum, with a total of $\omega_j^2 + \omega_j = (\omega_j+1)\omega_j$ times. Consequently,
\begin{equation}
 V_E^* = \frac1{N^2}\sum_{j\in\mathcal S_A}
       (\omega_j+1)\omega_j\sigma^2(\mathbf x_j)
 =\frac1{N^2}\sum_{\substack{k,l\in\mathcal U\\k\ne l}}
       \mathbf1\{k_1=l_1\}\sigma^2(\mathbf x_{k_1}).
 \label{eq:T_cond_star_pairwise}
\end{equation}
The first expression in (\ref{eq:T_cond_star_pairwise}) has the same form as the terms accounting for donor reuse in the variance formulas given by \citet{Kim_Fuller_Bell_2011} and \citet{Shao_2009} under nearest-neighbour imputation for missing survey data. In their settings, donors and recipients belong to the same sample and the number of times each donor is used is known. The second expression in (\ref{eq:T_cond_star_pairwise}) replaces the unobserved $\omega_j$ by a quadratic total over population pairs. A pair contributes when the two units share a donor, a relationship that can be determined whenever both units are included in~$\mathcal S_B$. The representation of $V_E^*$ as a quadratic population quantity allows the use of the so-called batch approach for estimation \citep{Sitter_Wu_2002}. Let $\hat\sigma^2(\mathbf x_{k_1})$ be a suitable estimate for $\sigma^2(\mathbf x_{k_1})$ to be discussed at the end of this section. The variance component $V_E^*$ can be estimated by 
\begin{equation}
 \hat V_E
 =\frac1{N^2}\sum_{\substack{k,l\in\mathcal S_B\\k\ne l}}
  \frac{\mathbf1\{k_1=l_1\}}{\pi_{kl}^B}
  \hat\sigma^2(\mathbf x_{k_1}),
 \label{eq:V_E_HT}
\end{equation}
where $\pi_{kl}^B$ are the second-order inclusion probabilities for the reference sample $\mathcal S_B$. Noting that $k_1$ is the donor in $\mathcal S_A$ for $k\in \mathcal S_B$, equation (\ref{eq:V_E_HT}) only involves $\hat\sigma^2(\mathbf x_{k_1})$ for $k_1 \in \mathcal S_A$. Computational implementation of (\ref{eq:V_E_HT}) requires identifying whether each pair $(k,l)$ in $\mathcal S_B$ shares the same donor, and approximating $\pi_{kl}^B$ using first-order inclusion probabilities if necessary.

We now discuss the estimation of the residual variance function $\sigma^2(\mathbf x_j)$ for $j\in \mathcal S_A$ under the superpopulation model $\xi$. Following~\citet{Abadie_Imbens_2006}, we use a matching estimator applied within the donor sample $\mathcal S_A$.
Let $J < n_A$ be a fixed positive integer;  let~$\ell_1(j),\ldots,\ell_J(j)$ be the $J$ nearest neighbours of donor~$j$
among~$\mathcal S_A\setminus\{j\}$. Define
\begin{equation}
 \hat\sigma^2(\mathbf x_j)
 =\frac{J}{J+1}\left\{
 y_j-\frac1J\sum_{m=1}^J y_{\ell_m(j)}\right\}^2.
 \label{eq:sigma_hat_original}
\end{equation}
When $J=1$, the estimate is half the squared difference between a donor's outcome and that of its own nearest neighbour in the donor sample, as used by~\citet{Shao_2009}.

As a matching estimator, $\hat\sigma^2(\mathbf x_j)$ in (\ref{eq:sigma_hat_original}) is also subject to a bias due to discrepancies in conditional means between matched units. Noting that $y_k=\psi(\mathbf x_k)+\epsilon_k$, the difference inside the braces in (\ref{eq:sigma_hat_original}) can be written as
\[
 \left\{\epsilon_j-\frac1J\sum_{m=1}^J\epsilon_{\ell_m(j)}\right\}
 +\left\{\psi(\mathbf x_j)-\frac1J\sum_{m=1}^J\psi(\mathbf x_{\ell_m(j)})\right\},
\]
where the first term only involves the residuals, with $\operatorname{Var}_{\xi}(\epsilon_j\mid \mathbf x_j)=\sigma^2(\mathbf x_j)$, and the second term is the discrepancy in conditional means between donor $j$ and its $J$ nearest neighbours. The square of the second term contributes a positive bias to $\hat\sigma^2(\mathbf x_j)$ for any $J$, and the bias is affected by the dimension $c$ through the distances between donor $j$ and its neighbours. The idea of bias correction in Section~\ref{sec:bias_correction} applies here. Replacing all the observed $y_k$ in (\ref{eq:sigma_hat_original}) by the corresponding fitted residuals $\hat{\epsilon}_k = y_k -\hat\psi_{\lambda_N}(\mathbf x_k)$ changes $\psi$ in the second term to $\psi-\hat\psi_{\lambda_N}$, as in $B^{\mathrm{bc}}_{\mathrm{NNI}}$ given in (\ref{eq:nni_bc_components}). The resulting estimator is denoted as $\hat\sigma^2_{\mathrm{bc}}(\mathbf x_j)$. 

In practical applications, point estimators can be computed from the mass-imputed dataset for $\mathcal S_B$. However, variance estimation requires access to both the reference sample $\mathcal S_B$ and the nonprobability sample $\mathcal S_A$. The distinction between producing the mass-imputed dataset and using it for inference is discussed by~\citet{Kim_Rao_2012} and~\citet{Kim_Park_Chen_Wu_2021}.

\section{Simulation Studies}
\label{sec:simulation_studies}

We report results from simulation studies on biases and variances of the nearest-neighbour mass imputation estimator and the bias-corrected estimator as well as the performance of the proposed variance estimator and related confidence intervals.

\subsection{Simulation Design}
\label{subsec:simulation_design}

Under the joint randomization framework involving $\xi q p$, each simulation run starts with a finite population of size $N$, generated from the chosen $\xi$ model. Components of the auxiliary variables $\mathbf x_i =(x_{i1},\ldots,x_{ic})^{\top}$ are independent with $x_{i1} \sim \operatorname{Exponential}(2)$ (with rate $2$, truncated to $[1,3]$), $x_{i2} \sim \operatorname{Uniform}[-1,1]$, $x_{i3} \sim \operatorname{Normal}(0,1)$ (truncated to~$[-2,2]$), and the pattern of distributions of the block of $(x_{i1},x_{i2},x_{i3})$ is repeated for $x_{i4}$, $x_{i5}$, etc. if $c\ge 4$. The truncation of $x_{i1}$ and $x_{i3}$ is to satisfy Assumptions~\ref{A1}--\ref{A3}. 

With the population size $N=100{,}000$ and a chosen dimension $c\in\{1,2,4,8\}$, the finite population values of the auxiliary variables $\{\mathbf x_i:i=1,2,\ldots,N\}$ are generated first. The values $y_i$ of the outcome variable are then generated by $y_i=\psi(\mathbf x_i)+\epsilon_i$, $i=1,2,\ldots,N$, where the conditional mean function is given by 
\begin{equation}
 \psi(\mathbf x_i)=2+\sum_{k=1}^c x_{ik}+\sum_{k=1}^c x_{ik}^2,
\label{mean_function}
\end{equation}
and the error terms $\epsilon_i$ are independent and identically distributed as $\operatorname{Normal}(0,\sigma^2)$. Let $\bar\psi_N=N^{-1}\sum_{i=1}^N\psi(\mathbf x_i)$ and 
$V_{\psi,N}=N^{-1}\sum_{i=1}^N\{\psi(\mathbf x_i)-\bar\psi_N\}^2$. We set 
 $\sigma^2=V_{\psi,N}(1-0.7^2)/0.7^2$. This choice of error variance for the $\xi$ model keeps the finite population correlation coefficient between the outcome variable $y$ and the mean function $\psi(\mathbf x)$ at approximately $0.7$ for all values of $c$. 

The nonprobability sample $\mathcal S_A$ of size $n_A$ is selected through Poisson sampling, with participation probabilities $p_{i,N}^A$ satisfying 
\[
 p_{i,N}^A=\operatorname{logit}^{-1}
 \left\{\alpha_{0,N}+0.3\sum_{k=1}^c x_{ik}\right\} \;\;\;\; {\rm and} \;\;\;\;
 \sum_{i=1}^N p_{i,N}^A=n_A^*,
\]
where $n_A^*$ is the expected sample size of $\mathcal S_A$ and determines the value of $\alpha_{0,N}$. Note that the selection of the nonprobability sample $\mathcal S_A$ is conditional on the given finite population for each simulation run and the realized sample size $n_A$ is a random number under Poisson sampling. We use a nonnegligible sampling fraction $n_A^*/N=5\%$ as required by Assumption~\ref{A7}. 

The reference probability sample $\mathcal S_B$ is selected using either simple random sampling without replacement (SRSWOR) or the inclusion probability proportional to size (PPS) sampling method. For the latter sampling design, the randomized systematic PPS sampling method is used with first-order inclusion probabilities given by $\pi_i^B=n_Bx_{i1}/\sum_{j=1}^Nx_{j1}$, where $n_B$ is the sample size. We use $n_B/N = 5\%$, a scenario where the matching bias of $\hat\mu_{\mathrm{NNI}}$ cannot be ignored when $c\ge 4$ and both the probability sampling for $\mathcal S_B$ and the imputation process contribute substantially to the variance of $\hat\mu_{\mathrm{NNI}}$. 
Section~S.6.1 of the Supplementary Material gives further implementation details and approximations for the design-based variance without involving second-order inclusion probabilities.

The true mean function $\psi(\mathbf x_i)$ for the outcome regression model is given by (\ref{mean_function}). For the bias-corrected estimator $\hat\mu^{\mathrm{bc}}_{\mathrm{NNI}}$, we consider two working models for the mean function. The first, denoted as \mbox{BC-L}, only includes linear terms and is specified as $\psi(\mathbf x_i) = \beta_{0,N}+\sum_{k=1}^c \beta_{1,k,N}x_{ik}$. The second, denoted as  \mbox{BC-Q}, includes both linear and quadratic terms and is given by $\psi(\mathbf x_i) = \beta_{0,N}+\sum_{k=1}^c \beta_{1,k,N}x_{ik}+\sum_{k=1}^c \beta_{2,k,N}x_{ik}^2$. It follows that the \mbox{BC-L} model is misspecified and the \mbox{BC-Q} model is correctly specified. The regression coefficients $\beta_{0,N}$, $\beta_{1,k,N}$ and $\beta_{2,k,N}$ in the working models are estimated using the ridge regression described in Section~\ref{subsec:bias_correction_linear_working_models} with penalty parameter $\lambda_N=N^{-1}$. 

We consider three methods for the mass imputation point estimator $\hat{\mu}_y$ of the finite population mean $\mu_y$: (i) the unadjusted single-donor nearest-neighbour imputation method, denoted as NNI; (ii) the bias-corrected imputation using a linear mean function for $\psi(\mathbf x_i)$, denoted as BC-L; and (iii) the bias-corrected imputation with $\psi(\mathbf x_i)$ including quadratic terms, denoted as BC-Q. 

The estimator $\hat{V}_D$ for the design variance component has a closed form under SRSWOR. For the randomized systematic PPS sampling, the H\'ajek variance approximation described in Section~S.6.1 of the Supplementary Material is used. The estimator $\hat{V}_E$ for the residual variance component is computed with $\pi_{kl}^B$ approximated by $\pi_k^B\pi_l^B$ under both sampling designs. We use $J=1$ for the estimator $\hat{\sigma}^2(\mathbf x_j)$ given in (\ref{eq:sigma_hat_original}) under NNI and for the estimator $\hat\sigma^2_{\mathrm{bc}}(\mathbf x_j)$ under BC-L and BC-Q.

\subsection{Simulation Results}
\label{subsec:simulation_results}

We evaluate the performance of the point estimator $\hat{\mu}_y$ through the standardized bias as measured by (Bias of $\hat{\mu}_y$)/SD and the performance of the variance estimator $\hat{V}$ using the relative bias ($\%$), which is computed as $100\times$(Bias of $\hat{V}$)$/V$. 
The SD of the estimator $\hat{\mu}_y$ is the square root of the variance $V=\operatorname{Var}_{\xi qp}(\hat{\mu}_y-\mu_y)$. The bias of $\hat{\mu}_y$ and the bias of $\hat{V}$ are computed respectively by $B^{-1}\sum_{b=1}^B(\hat{\mu}_{yb}-\mu_{yb})$ and $B^{-1}\sum_{b=1}^B(\hat{V}_{b}-V)$, where $\hat{\mu}_{yb}$ and $\hat{V}_{b}$ are respectively the point estimator and variance estimator computed from the $b$th simulated samples, $\mu_{yb}$ is the finite population mean in the $b$th simulation run, and $B$ is the total number of simulation runs. The value of $V$ is unknown and is approximated by the empirical variance of $\hat{\mu}_{yb}-\mu_{yb}$ over the $B$ simulation runs.  
The proposed variance estimator is $\hat{V} = \hat V_D+\hat V_E$, but we also include the relative bias for $\hat{V} = \hat V_D$ to demonstrate the consequence of ignoring the residual variance component. The coverage probability of the $95\%$ Wald-type confidence intervals is computed as 
$B^{-1}\sum_{b=1}^B \mathbf 1\{\hat{L}_b < \mu_{yb}<\hat{U}_b\}$, where $\hat{L}_b = \hat{\mu}_{yb} - 1.96\hat{V}_b^{1/2}$ and $\hat{U}_b = \hat{\mu}_{yb} + 1.96\hat{V}_b^{1/2}$ with $\hat{V} = \hat V_D+\hat V_E$.

\begin{table}[t]
\caption{Simulation Results on Biases, Variance Estimators, and Confidence Intervals}
\label{tab:joint_inference_main}
\begin{tabular*}{\textwidth}{@{\extracolsep{\fill}}l c l rrr r@{}}
\toprule
& & \multicolumn{2}{c}{Point estimator $\hat{\mu}_y$} & \multicolumn{2}{c}{Relative bias of $\hat{V}$ (\%)} & Confidence interval \\
\cmidrule(lr){3-4} \cmidrule(lr){5-6} \cmidrule(lr){7-7}
Design $p$ & $c$ & Method & Bias/SD &  $\hat{V} = \hat V_D$ & $\hat{V} = \hat V_D+\hat V_E$ & Coverage (\%) \\
\midrule
SRSWOR & 1 & NNI & 0.005 & $-$43.98 & 0.25 & 95.02 \\
&  & \mbox{BC-L} & 0.005 & $-$43.98 & 0.25 & 95.02 \\
&  & \mbox{BC-Q} & 0.005 & $-$43.98 & 0.25 & 95.02 \\
\addlinespace
& 2 & NNI & $-$0.018 & $-$40.76 & 0.96 & 95.12 \\
&  & \mbox{BC-L} & $-$0.005 & $-$40.74 & 0.95 & 95.12 \\
&  & \mbox{BC-Q} & 0.000 & $-$40.73 & 0.96 & 95.12 \\
\addlinespace
& 4 & NNI & $-$0.643 & $-$40.60 & 1.91 & 90.50 \\
&  & \mbox{BC-L} & $-$0.275 & $-$40.19 & 1.50 & 94.29 \\
&  & \mbox{BC-Q} & $-$0.002 & $-$40.08 & 1.38 & 95.15 \\
\addlinespace
& 8 & NNI & $-$3.024 & $-$45.19 & 2.54 & 14.93 \\
&  & \mbox{BC-L} & $-$2.086 & $-$43.38 & 0.50 & 45.16 \\
&  & \mbox{BC-Q} & $-$0.004 & $-$42.68 & 0.72 & 95.02 \\
\addlinespace
PPS & 1 & NNI & 0.003 & $-$58.89 & $-$0.38 & 94.89 \\
&  & \mbox{BC-L} & 0.003 & $-$58.89 & $-$0.38 & 94.89 \\
&  & \mbox{BC-Q} & 0.003 & $-$58.89 & $-$0.38 & 94.89 \\
\addlinespace
& 2 & NNI & $-$0.022 & $-$53.69 & $-$0.13 & 94.91 \\
&  & \mbox{BC-L} & $-$0.008 & $-$53.70 & $-$0.15 & 94.93 \\
&  & \mbox{BC-Q} & $-$0.002 & $-$53.69 & $-$0.15 & 94.93 \\
\addlinespace
& 4 & NNI & $-$0.635 & $-$42.50 & 0.33 & 90.17 \\
&  & \mbox{BC-L} & $-$0.268 & $-$42.59 & $-$0.09 & 94.14 \\
&  & \mbox{BC-Q} & 0.008 & $-$42.50 & $-$0.20 & 94.97 \\
\addlinespace
& 8 & NNI & $-$2.832 & $-$39.99 & 1.88 & 19.71 \\
&  & \mbox{BC-L} & $-$2.002 & $-$40.31 & 0.10 & 48.32 \\
&  & \mbox{BC-Q} & $-$0.005 & $-$39.38 & 0.37 & 95.04 \\
\bottomrule
\end{tabular*}
\end{table}

Table~\ref{tab:joint_inference_main} reports simulation results on the standardized bias of $\hat{\mu}_y$, the relative bias ($\%$) of $\hat{V}$, and coverage probabilities of $95\%$ confidence intervals for $c=1$, $2$, $4$ and $8$. The scenarios of $c=1$ and $c=2$ represent cases where the matching bias is negligible, $c=4$ represents a boundary case where the dimension of $\mathbf x$ affects the bias, and $c=8$ represents a clear-cut scenario where the matching bias is not negligible.  
Section~S.6.2 of the Supplementary Material contains simulation results for $n_B=316\approx N^{1/2}$, a scenario where the sampling fraction $n_B/N$ is negligible. All results are based on $B = 100{,}000$ simulation runs. 

Major findings from Table~\ref{tab:joint_inference_main} can be summarized as follows. (1) The biases of $\hat{\mu}_{\rm NNI}$ are negligible when $c=1$ and $c=2$. There are nonnegligible biases in $\hat{\mu}_{\rm NNI}$ when $c=4$, and the biases become much more pronounced when $c=8$. The bias-corrected estimator $\hat{\mu}_{\rm NNI}^{\rm bc}$ reduces the biases under the misspecified model BC-L by an appreciable amount and removes the biases almost completely under the correctly specified model BC-Q. (2) The variance estimator $\hat{V}=\hat{V}_D+\hat{V}_E$, which includes contributions from the design and the residual components, works well, while the estimator $\hat{V}=\hat{V}_D$ significantly underestimates the true variance. (3) The Wald-type confidence interval for $\mu_y$ using the proposed variance estimator leads to valid coverage probability for all three methods when $c=1$ and $c=2$ and under both working models for $\psi(\mathbf x)$ when $c=4$, but only the correctly specified working model BC-Q gives valid results when $c=8$. The coverage probabilities are below the nominal value when $c=4$ and $c=8$ with the unadjusted point estimator $\hat{\mu}_{\rm NNI}$. (4) The two probability sampling designs for $\mathcal S_B$, namely, SRSWOR and randomized systematic PPS sampling, do not dramatically alter the results.

\section{Concluding Remarks}
\label{sec:conclusion}

Nearest-neighbour imputation methods have been studied in the context of missing data analysis and causal inference. In the context of data integration under a two-sample setting for the analysis of nonprobability samples, the method was first proposed by \cite{Rivers_2007}. Nearest-neighbour mass imputation estimators are more robust than those based on parametric or semiparametric imputation methods such as those described in \citet{Kim_Park_Chen_Wu_2021}. 

Our paper addresses two issues of both theoretical and practical importance in the bias and variance of nearest-neighbour mass imputation estimators for the finite population mean. We demonstrated how the negligibility of the matching bias depends on the number of matching variables and the sampling fraction of the reference probability sample. The magic number is $c=4$ as shown in Corollary~\ref{cor:matching_bias}: the bias is typically negligible when $c<4$ but a procedure for bias correction may become necessary when $c>4$. 

The joint randomization framework involving a superpopulation model $\xi$ and the survey design $p$ has been widely used in survey sampling. When the sampling fraction $n/N$ is small for a probability sample of size $n$, variance estimation typically amounts to estimating the design variance component. See, for instance, Chapter~7 of \cite{Wu_Thompson_2020}. For nearest-neighbour mass imputation estimators, the residual variance component can be significantly large and cannot be omitted in variance estimation, as shown by the simulation results on the performance of $\hat{V}=\hat{V}_D$  reported in Section~\ref{subsec:simulation_results}. The theoretical results presented in our paper indicate that the variance of the bias-corrected estimator is asymptotically equivalent to that of the unadjusted estimator. 

There is an important implicit assumption for all imputation-based approaches: the auxiliary variables $\mathbf x$ need to have reasonable prediction power for the study variable $y$ in order to have an efficient imputation-based estimator. Another implicit assumption under the two-sample setting for mass imputation is that the auxiliary variables $\mathbf x$ are available in both samples. While the choices of auxiliary variables to be included in the nonprobability sample can be viewed as part of the ``current effort'', existing reference probability samples and the available auxiliary variables are often confined by the specific objectives of the studies in the past. This leads to the argument in \cite{Wu_2022} on the importance of a few high-quality national probability surveys with rich information on auxiliary variables for the analysis of nonprobability survey samples.

\begin{supplement}
\stitle{Supplementary Material for ``Bias and Variance of Nearest-Neighbour Mass Imputation Estimators for Integrating Probability and Nonprobability Samples''}
\sdescription{This supplementary material contains some preliminary results, the proofs of Theorems~\ref{theorem_bias}--\ref{theorem_bias_correction} and Corollary~\ref{cor:variance_scale}, and additional details and results for the simulation studies.}
\end{supplement}

\section*{Statement on AI use}

The authors used ChatGPT (OpenAI) and Claude (Anthropic) to improve the grammar and clarity of selected passages. The authors reviewed all revisions and take full responsibility for the final manuscript.

\bibliographystyle{spr-ims-nameyear}
\bibliography{reference}

@article{Neyman_1934,
  author  = {Neyman, Jerzy},
  title   = {On the two different aspects of the representative method: The method of stratified sampling and the method of purposive selection},
  journal = {Journal of the Royal Statistical Society},
  year    = {1934},
  volume  = {97},
  number  = {4},
  pages   = {558--625},
  doi     = {10.2307/2342192}
}

@book{Wu_Thompson_2020,
  author    = {Wu, Changbao and Thompson, Mary E.},
  title     = {Sampling Theory and Practice},
  series    = {ICSA Book Series in Statistics},
  year      = {2020},
  publisher = {Springer},
  address   = {Cham},
  doi       = {10.1007/978-3-030-44246-0}
}

@article{Baker_et_al_2013,
  title = {Summary report of the {AAPOR} task force on non-probability sampling},
  author = {Baker, Reg and Brick, J. Michael and Bates, Nancy A. and Battaglia, Mike and Couper, Mick P. and Dever, Jill A. and Gile, Krista J. and Tourangeau, Roger},
  journal = {Journal of Survey Statistics and Methodology},
  volume = {1},
  number = {2},
  pages = {90--143},
  year = {2013},
  doi = {10.1093/jssam/smt008}
}

@article{Meng_2018,
  title = {Statistical paradises and paradoxes in big data ({I}): {Law} of large populations, big data paradox, and the 2016 {US} presidential election},
  author = {Meng, Xiao-Li},
  journal = {The Annals of Applied Statistics},
  volume = {12},
  number = {2},
  pages = {685--726},
  year = {2018},
  doi = {10.1214/18-AOAS1161SF}
}

@article{Elliott_Valliant_2017,
  title = {Inference for nonprobability samples},
  author = {Elliott, Michael R. and Valliant, Richard},
  journal = {Statistical Science},
  volume = {32},
  number = {2},
  pages = {249--264},
  year = {2017},
  doi = {10.1214/16-STS598}
}

@article{Yang_Kim_2020,
  title = {Statistical data integration in survey sampling: A review},
  author = {Yang, Shu and Kim, Jae Kwang},
  journal = {Japanese Journal of Statistics and Data Science},
  volume = {3},
  number = {2},
  pages = {625--650},
  year = {2020},
  doi = {10.1007/s42081-020-00093-w}
}

@article{Wu_2022,
  title = {Statistical inference with non-probability survey samples},
  author = {Wu, Changbao},
  journal = {Survey Methodology},
  volume = {48},
  number = {2},
  pages = {283--311},
  year = {2022}
}

@article{Yang_Kim_Song_2020,
  title = {Doubly robust inference when combining probability and non-probability samples with high dimensional data},
  author = {Yang, Shu and Kim, Jae Kwang and Song, Rui},
  journal = {Journal of the Royal Statistical Society: Series B (Statistical Methodology)},
  volume = {82},
  number = {2},
  pages = {445--465},
  year = {2020},
  doi = {10.1111/rssb.12354}
}

@article{Chen_Yang_Kim_2022,
  title = {Nonparametric mass imputation for data integration},
  author = {Chen, Sixia and Yang, Shu and Kim, Jae Kwang},
  journal = {Journal of Survey Statistics and Methodology},
  volume = {10},
  number = {1},
  pages = {1--24},
  year = {2022},
  doi = {10.1093/jssam/smaa036}
}

@misc{Rivers_2007,
  title = {Sampling for web surveys},
  author = {Rivers, Douglas},
  year = {2007},
  howpublished = {Paper prepared for the 2007 Joint Statistical Meetings, Salt Lake City, UT, 1 August 2007}
}

@article{Chen_Shao_2000,
  title = {Nearest neighbor imputation for survey data},
  author = {Chen, Jiahua and Shao, Jun},
  journal = {Journal of Official Statistics},
  volume = {16},
  number = {2},
  pages = {113--131},
  year = {2000}
}

@article{Chen_Li_Wu_2020,
  title = {Doubly robust inference with nonprobability survey samples},
  author = {Chen, Yilin and Li, Pengfei and Wu, Changbao},
  journal = {Journal of the American Statistical Association},
  volume = {115},
  number = {532},
  pages = {2011--2021},
  year = {2020},
  doi = {10.1080/01621459.2019.1677241}
}

@article{Shao_2009,
  title = {Nonparametric variance estimation for nearest neighbor imputation},
  author = {Shao, Jun},
  journal = {Journal of Official Statistics},
  volume = {25},
  number = {1},
  pages = {55--62},
  year = {2009}
}

@misc{Czerniawska_Chlebicki_Chrostowski_Beresewicz_2026,
  title = {Data integration of non-probability and probability samples with deterministic predictive mean matching},
  author = {Czerniawska, Aniela and Chlebicki, Piotr and Chrostowski, {\L}ukasz and Ber{\k{e}}sewicz, Maciej},
  year = {2026},
  note = {Available at arXiv:2403.13750}
}

@article{Kim_Park_Chen_Wu_2021,
  title = {Combining non-probability and probability survey samples through mass imputation},
  author = {Kim, Jae Kwang and Park, Seho and Chen, Yilin and Wu, Changbao},
  journal = {Journal of the Royal Statistical Society: Series A (Statistics in Society)},
  volume = {184},
  number = {3},
  pages = {941--963},
  year = {2021},
  doi = {10.1111/rssa.12696}
}

@article{Yang_Kim_Hwang_2021,
  title = {Integration of data from probability surveys and big found data for finite population inference using mass imputation},
  author = {Yang, Shu and Kim, Jae Kwang and Hwang, Youngdeok},
  journal = {Survey Methodology},
  volume = {47},
  number = {1},
  pages = {29--58},
  year = {2021}
}

@article{Rubin_1973,
  title = {The use of matched sampling and regression adjustment to remove bias in observational studies},
  author = {Rubin, Donald B.},
  journal = {Biometrics},
  volume = {29},
  number = {1},
  pages = {185--203},
  year = {1973},
  doi = {10.2307/2529685}
}

@article{Abadie_Imbens_2006,
  title = {Large sample properties of matching estimators for average treatment effects},
  author = {Abadie, Alberto and Imbens, Guido W.},
  journal = {Econometrica},
  volume = {74},
  number = {1},
  pages = {235--267},
  year = {2006},
  doi = {10.1111/j.1468-0262.2006.00655.x}
}

@article{Abadie_Imbens_2011,
  title = {Bias-corrected matching estimators for average treatment effects},
  author = {Abadie, Alberto and Imbens, Guido W.},
  journal = {Journal of Business \& Economic Statistics},
  volume = {29},
  number = {1},
  pages = {1--11},
  year = {2011},
  doi = {10.1198/jbes.2009.07333}
}

@misc{Chen_Han_2024,
  title = {Limit theorems of matching estimators with a fixed number of matches},
  author = {Chen, Songliang and Han, Fang},
  year = {2026},
  note = {Available at arXiv:2411.05758}
}

@article{Holzmann_Meister_2026,
  title = {Multivariate root-$n$-consistent smoothing parameter-free matching estimators and estimators of inverse density weighted expectations},
  author = {Holzmann, Hajo and Meister, Alexander},
  journal = {The Annals of Statistics},
  volume = {54},
  number = {1},
  pages = {300--323},
  year = {2026},
  doi = {10.1214/25-AOS2568}
}

@article{Viel_Truquet_Yamane_2025,
  title = {Convergence rate for nearest neighbour matching: Geometry of the domain and higher-order regularity},
  author = {Viel, Simon and Truquet, Lionel and Yamane, Ikko},
  journal = {Bernoulli},
  year = {2025},
  note = {To appear. Available at arXiv:2504.21633}
}

@article{Hajek_1964,
  title = {Asymptotic theory of rejective sampling with varying probabilities from a finite population},
  author = {H{\'a}jek, Jaroslav},
  journal = {The Annals of Mathematical Statistics},
  volume = {35},
  number = {4},
  pages = {1491--1523},
  year = {1964},
  doi = {10.1214/aoms/1177700375}
}

@article{Berger_2004,
  title = {A simple variance estimator for unequal probability sampling without replacement},
  author = {Berger, Yves G.},
  journal = {Journal of Applied Statistics},
  volume = {31},
  number = {3},
  pages = {305--315},
  year = {2004},
  doi = {10.1080/0266476042000184046}
}

@article{Haziza_Mecatti_Rao_2008,
  title = {Evaluation of some approximate variance estimators under the {Rao--Sampford} unequal probability sampling design},
  author = {Haziza, David and Mecatti, Fulvia and Rao, J. N. K.},
  journal = {Metron},
  volume = {66},
  number = {1},
  pages = {91--108},
  year = {2008}
}

@article{Xia_Zhang_Fuller_2025,
  title = {Estimation for nearest neighbor imputed survey data},
  author = {Xia, Xintao and Zhang, Xiaofei and Fuller, Wayne A.},
  journal = {Journal of Survey Statistics and Methodology},
  volume = {13},
  number = {3},
  pages = {333--348},
  year = {2025},
  doi = {10.1093/jssam/smae048}
}

@article{Sitter_Wu_2002,
  title = {Efficient estimation of quadratic finite population functions in the presence of auxiliary information},
  author = {Sitter, Randy R. and Wu, Changbao},
  journal = {Journal of the American Statistical Association},
  volume = {97},
  number = {458},
  pages = {535--543},
  year = {2002},
  doi = {10.1198/016214502760047069}
}

@article{Bethlehem_2010,
  author = {Bethlehem, Jelke},
  title = {Selection bias in web surveys},
  journal = {International Statistical Review},
  year = {2010}, volume = {78}, number = {2}, pages = {161--188},
  doi = {10.1111/j.1751-5823.2010.00112.x}
}

@article{Kim_Rao_2012,
  author = {Kim, Jae Kwang and Rao, J. N. K.},
  title = {Combining data from two independent surveys: A model-assisted approach},
  journal = {Biometrika},
  year = {2012}, volume = {99}, number = {1}, pages = {85--100},
  doi = {10.1093/biomet/asr063}
}

@article{Chen_Shao_2001,
  author = {Chen, Jiahua and Shao, Jun},
  title = {Jackknife variance estimation for nearest-neighbor imputation},
  journal = {Journal of the American Statistical Association},
  year = {2001}, volume = {96}, number = {453}, pages = {260--269},
  doi = {10.1198/016214501750332839}
}

@article{Kim_Fuller_Bell_2011,
  author = {Kim, Jae Kwang and Fuller, Wayne A. and Bell, William R.},
  title = {Variance estimation for nearest neighbor imputation for {US Census} long form data},
  journal = {The Annals of Applied Statistics},
  year = {2011}, volume = {5}, number = {2A}, pages = {824--842},
  doi = {10.1214/10-AOAS419}
}

@article{Sarndal_1992,
 author = {S{\"a}rndal, Carl-Erik},
 title = {Methods for estimating the precision of survey estimates when imputation has been used},
 journal = {Survey Methodology},
 year = {1992}, volume = {18}, number = {2}, pages = {241--252}
}

@article{Yang_Kim_2020_PMM,
 author = {Yang, Shu and Kim, Jae Kwang},
 title = {Asymptotic theory and inference of predictive mean matching imputation using a superpopulation model framework},
 journal = {Scandinavian Journal of Statistics},
 year = {2020}, volume = {47}, number = {3}, pages = {839--861},
 doi = {10.1111/sjos.12429}
}

@article{Chen_Li_Wu_2023_Undercoverage,
  author = {Chen, Yilin and Li, Pengfei and Wu, Changbao},
  title = {Dealing with undercoverage for non-probability survey samples},
  journal = {Survey Methodology},
  year = {2023},
  volume = {49},
  number = {2},
  pages = {497--515}
}

@article{Hoerl_Kennard_1970,
  author = {Hoerl, Arthur E. and Kennard, Robert W.},
  title = {Ridge regression: Biased estimation for nonorthogonal problems},
  journal = {Technometrics},
  year = {1970},
  volume = {12},
  number = {1},
  pages = {55--67},
  doi = {10.1080/00401706.1970.10488634}
}

@article{Horvitz_Thompson_1952,
  author = {Horvitz, D. G. and Thompson, D. J.},
  title = {A generalization of sampling without replacement from a finite universe},
  journal = {Journal of the American Statistical Association},
  year = {1952},
  volume = {47},
  number = {260},
  pages = {663--685},
  doi = {10.1080/01621459.1952.10483446}
}

\end{document}